\documentclass[12pt,reqno]{amsart} 

\usepackage{mathrsfs,amsfonts,amsthm,amsmath,amssymb,thmtools} 
\usepackage[dvipsnames]{xcolor} 

\renewcommand{\baselinestretch}{1.1}  
\usepackage{enumitem}                
\usepackage{lineno}                 

\usepackage[numbers,sort&compress]{natbib}  

\usepackage{graphics}
\usepackage{graphicx}   
\graphicspath{{images/}} 
\usepackage{subfig}     
\usepackage{rotating}

\usepackage[hyperindex, pdfencoding = auto, psdextra, bookmarksdepth = 4]{hyperref}  
\hypersetup{
    bookmarksopen      = true,
    bookmarksopenlevel = 1,
    bookmarksnumbered  = true,
    pdftitle    = {},
    pdfauthor   = {},
    linktoc     = page,
    anchorcolor = green,
    colorlinks  = true,        
    linkcolor   = black,
    citecolor   = blue,
    filecolor   = blue,
    urlcolor    = magenta,
}

\usepackage[capitalise, noabbrev, nameinlink]{cleveref}    

\theoremstyle{plain}

\newtheorem{theorem}{Theorem}[section]
\newtheorem{lemma}[theorem]{Lemma}

\newtheorem{proposition}[theorem]{Proposition}
\newtheorem{corollary}[theorem]{Corollary}

\theoremstyle{definition}   

\newtheorem{remark}[theorem]{Remark}

\makeatletter
    \def\subsection{\@startsection{subsection}{2}%
    \z@{.5\linespacing\@plus.7\linespacing}{.3\linespacing}%
    {\normalfont\bfseries}}
\makeatother 

\makeatletter                                         
    \newcommand{\LeftEqNo}{\let\veqno\@@leqno}        
\makeatother

\numberwithin{equation}{section}                      

\begin{document}

\

\vspace{-2cm}

\title[Irreducibility of KS-algebras]{Irreducibility of Kadison--Singer algebras}

\author{Lu Cui}
\address{Lu Cui, College of Science, China University of Petroleum (East China), Qingdao, 266580, China}
\email{nilu@upc.edu.cn}


\makeatletter
\@namedef{subjclassname@2020}{%
  \textup{2020} Mathematics Subject Classification}
\makeatother


\begin{abstract}
In this paper, we introduce the augmented triangular algebra $\mathcal A_{\mathcal T}$ on the Hilbert space $\mathcal H=\mathbb C\oplus\ell^2(\mathbb Z)$ and prove that it is a reducible Kadison--Singer algebra with scalar diagonal, giving a negative answer to a conjecture of Ge and Yuan.
We show that every infinite-dimensional Hilbert space admits a reducible Kadison--Singer algebra, whereas every finite-dimensional Kadison--Singer algebra is irreducible and acts on a finite-dimensional Hilbert space.
Irreducibility also holds for strong Kadison--Singer algebras and those with countable invariant subspace lattices.
Moreover, every reflexive algebra admits an amplification similar to a strong Kadison--Singer algebra. 
Finally, we compute the first continuous Hochschild cohomology groups of $\mathcal A_{\mathcal T}$ with coefficients in $\mathcal A_{\mathcal T}$ and $\mathcal B(\mathcal H)$ and show that both are infinite dimensional.
\end{abstract}

\maketitle

\section{Introduction}

The study of triangular operator algebras on Hilbert spaces was initiated by Kadison and Singer \cite{KS-60}.
Motivated by their work, Ge and Yuan \cite{GY-10-I,GY-10-II} introduced Kadison--Singer algebras (KS-algebras for short), which may be viewed as a noncommutative generalization of nest algebras.
The theory of KS-algebras is closely related to that of von Neumann algebras.
Indeed, the map $\mathcal A\mapsto\operatorname{Lat}\mathcal A$ induces a one-to-one correspondence between KS-algebras and KS-lattices, which are minimal among reflexive lattices of projections generating the same von Neumann algebra.
In \cite{GY-10-I}, Ge and Yuan constructed a class of KS-algebras whose diagonals are hyperfinite factors.
In \cite{GY-10-II}, they further developed the theory using free probability and investigated the topological structure of the associated lattices of invariant projections.

Since then, various classes of KS-algebras have been constructed and studied.
Wang and Yuan \cite{WY-11} constructed a class of KS-algebras by adjoining a rank-one projection to a maximal nest.
Hou \cite{Hou-10} studied a more general construction involving nests and separating vectors.
Hou and Yuan \cite{HY-12} investigated minimal generating reflexive lattices of projections in finite von Neumann algebras.
In particular, they generalized the results of Ge and Yuan on three free projections to double triangle lattices.
Dong and Wang \cite{DW-13,DW-15} investigated the maximality of KS-algebras among larger classes of operator algebras with the same diagonal.

Recently, several structural properties of KS-algebras have been investigated.
An, Cheng, and Sheng \cite{ACS-24} constructed a new class of KS-algebras and studied their cohomology groups.
Yan, Yang, Yuan, and Wu \cite{YYYW-24} showed that isometric isomorphism is equivalent to unitary equivalence for certain classes of KS-algebras.
An, Fang, and Zhao \cite{AFZ-25} constructed a new class of KS-lattices and studied bounded derivations and Lie triple derivations on KS-algebras.
An, Qin, Qian, and Su \cite{AQQS-26} investigated the structure of KS-algebras and gave new constructions of KS-lattices.

We briefly recall some definitions and notation for the reader's convenience.
Let $\mathcal H$ be a complex Hilbert space and let $\mathcal P(\mathcal H)$ denote the set of projections in $\mathcal B(\mathcal H)$.
For any $\mathcal S\subseteq\mathcal B(\mathcal H)$ and $\mathcal L\subseteq\mathcal P(\mathcal H)$, write
\begin{align*}
	\operatorname{Lat}\mathcal S
	&=\{P\in\mathcal P(\mathcal H)\colon TP=PTP~\text{for all}~T\in\mathcal S\},\\
	\operatorname{Alg}\mathcal L
	&=\{T\in\mathcal B(\mathcal H)\colon TP=PTP~\text{for all}~P\in\mathcal L\}.
\end{align*}
An algebra $\mathcal A\subseteq\mathcal B(\mathcal H)$ is said to be \emph{reflexive} if $\mathcal A=\operatorname{Alg}\operatorname{Lat}\mathcal A$.
Similarly, a lattice $\mathcal L$ of projections is said to be \emph{reflexive} if $\mathcal L=\operatorname{Lat}\operatorname{Alg}\mathcal L$.
The \emph{diagonal} of $\mathcal A$ is defined by $\Delta(\mathcal A)=\mathcal A\cap\mathcal A^*$.
Note that $\Delta(\operatorname{Alg}\mathcal L)=\mathcal L'$.

Following Ge and Yuan \cite{GY-10-I,GY-10-II}, a reflexive algebra $\mathcal A$ is called a \emph{KS-algebra} if it is maximal among all reflexive algebras with the same diagonal.
A KS-algebra is called a \emph{strong KS-algebra} \cite[Definitions~1.1 and~1.2]{DW-13} if it is maximal among all algebras with the same diagonal.
A lattice $\mathcal L$ of projections is called a \emph{KS-lattice} if $\mathcal L=\operatorname{Lat}\mathcal A$ for some KS-algebra $\mathcal A$.
Equivalently, $\mathcal L$ is minimal among all reflexive lattices of projections generating the von Neumann algebra $\mathcal L''$.

An algebra $\mathcal A$ is said to be \emph{irreducible} if $W^*(\mathcal A)'=\mathbb CI$, where $W^*(\mathcal A)$ is the von Neumann algebra generated by $\mathcal A$.
Since every nest algebra is irreducible, it is natural to ask whether the same is true for KS-algebras.
In \cite[Conjecture~1]{GY-10-I}, Ge and Yuan conjectured that every KS-algebra is irreducible.
An, Zhao, Cheng, and Fang \cite[Theorem~2.1]{AZCF-24} verified the conjecture for finite KS-lattices on finite-dimensional Hilbert spaces.
He, Liu, and An \cite[Theorem~2.2]{HLA-26} verified it for KS-algebras with distributive invariant subspace lattices.

In this paper, we give a negative answer to the conjecture of Ge and Yuan.
More precisely, we prove the following theorem.

\begin{theorem}\label{thm irreducible}
Let $\mathcal H$ be a Hilbert space.
Then every KS-algebra on $\mathcal H$ is irreducible if and only if $\mathcal H$ is finite dimensional.
\end{theorem}

The key to the infinite-dimensional case of \cref{thm irreducible} is the augmented triangular algebra $\mathcal A_{\mathcal T}$ on the Hilbert space $\mathcal H=\mathbb C\oplus\ell^2(\mathbb Z)$ defined in \eqref{equ AT}.
We show in \cref{prop AT-reducible} that $\mathcal A_{\mathcal T}$ is a reducible KS-algebra with scalar diagonal.
The general infinite-dimensional case then follows by amplification.

For the finite-dimensional case, we prove a more general result in \cref{cor finite-reducing}, namely that every KS-algebra has at most one nonzero finite-dimensional reducing subspace.
We further show in \cref{prop finite} that if $\mathcal A\subseteq\mathcal B(\mathcal H)$ is a finite-dimensional KS-algebra, then
\begin{equation*}
	\dim\mathcal H\leqslant4(\dim\mathcal A)^2-\dim\mathcal A.
\end{equation*}
It follows from \cref{thm irreducible} that every finite-dimensional KS-algebra is irreducible.
Combining \cref{prop finite} with the results of Dong and Wang \cite{DW-13} and Yuan \cite{Yuan-26}, we classify finite-dimensional abelian KS-algebras up to unitary equivalence in \cref{cor abelian}.

We also show in \cref{prop reducing}~(3) that $W^*(\mathcal A)'$ is a finite von Neumann algebra for every KS-algebra $\mathcal A$.
Moreover, by \cref{prop reducing}~(5), the invariant projection lattice of every reducible KS-algebra contains a homeomorphic copy of the closed unit disk in the operator norm topology.
Consequently, every KS-algebra with a countable invariant subspace lattice is irreducible (see \cref{cor countable}).
The augmented triangular algebra $\mathcal A_{\mathcal T}$ shows that the countability assumption cannot be replaced by separability in the operator norm topology.

Our second theorem relates reflexive algebras to strong KS-algebras through amplification and similarity.
Throughout this paper, $\overline{\otimes}$ denotes the weak operator closure of the algebraic tensor product.

\begin{theorem}\label{thm amplification}
Let $\mathcal A\subseteq\mathcal B(\mathcal H)$ be a reflexive algebra.
Then there exists a nonseparable Hilbert space $\mathcal G$ such that $\mathcal A\,\overline{\otimes}\,\mathcal B(\mathcal G)$ is similar to a strong KS-algebra.
\end{theorem}

We show in \cref{prop reducing}~(1) that every strong KS-algebra is irreducible.
In particular, the augmented triangular algebra $\mathcal A_{\mathcal T}$ provides an example of a KS-algebra which is not a strong KS-algebra, a possibility discussed in \cite[Remark~4.3]{DW-15}.
As an application of \cref{thm amplification}, we show in \cref{cor applications}~(3) that a reducible KS-algebra can be similar to a strong KS-algebra.
Consequently, neither irreducibility nor the strong KS property is invariant under similarity among KS-algebras.

In \cref{cor applications}~(1) and~(2), we show that every abelian von Neumann algebra is isomorphic, as a Banach algebra, to the center of a strong KS-algebra and that every reflexive lattice of projections is order isomorphic to the invariant projection lattice of a strong KS-algebra.
Hou and Yuan \cite[Corollary~3.2 and Remark~3.2]{HY-12} constructed finite-dimensional simple KS-algebras.
In \cref{cor applications}~(4), we construct an infinite-dimensional semisimple strong KS-algebra acting on a nonseparable Hilbert space and containing no nonzero compact operators.

Finally, we return to the augmented triangular algebra $\mathcal A_{\mathcal T}$ and compute its first continuous Hochschild cohomology groups.

\begin{theorem}\label{thm cohomology}
The augmented triangular algebra $\mathcal A_{\mathcal T}$ satisfies
\begin{equation*}
	(1)~H^1(\mathcal A_{\mathcal T},\mathcal A_{\mathcal T})
	\cong\ell^\infty(\mathbb Z)/\mathbb C\mathbf 1,
	\qquad
	(2)~H^1(\mathcal A_{\mathcal T},\mathcal B(\mathcal H))
	\cong\ell^\infty(\mathbb Z)^*,
\end{equation*}
where $\mathbf 1$ denotes the constant sequence with value $1$.
\end{theorem}

The paper is organized as follows.
In \Cref{sec irreducibility}, we introduce the augmented triangular algebra $\mathcal A_{\mathcal T}$ and prove \cref{thm irreducible}.
We also obtain a dimension estimate for finite-dimensional KS-algebras and classify finite-dimensional abelian KS-algebras up to unitary equivalence.
In \Cref{sec similarity}, we investigate reducing projections of KS-algebras and prove \cref{thm amplification} together with several applications.
Finally, \Cref{sec cohomology} is devoted to the proof of \cref{thm cohomology}.

\section{Irreducibility of Kadison--Singer algebras}
\label{sec irreducibility}

In this section, we prove \cref{thm irreducible}.
We settle the infinite-dimensional case by constructing a reducible KS-algebra with scalar diagonal.
The finite-dimensional case follows from a general criterion concerning reducing projections of KS-algebras.
We also obtain a dimension estimate for finite-dimensional KS-algebras.

\subsection{The augmented triangular algebra}
\label{subsec augmented}

We begin by introducing the augmented triangular algebra and determining its invariant projection lattice.

Let $\mathcal T$ be the strictly upper triangular operator algebra on $\ell^2(\mathbb Z)$ with respect to the canonical orthonormal basis $\{e_n\}_{n\in\mathbb Z}$.
That is, an operator $T$ on $\ell^2(\mathbb Z)$ lies in $\mathcal T$ if and only if $\langle Te_m,e_n\rangle=0$ whenever $m\leqslant n$.
The \emph{augmented triangular algebra} on $\mathbb C\oplus\ell^2(\mathbb Z)$ is defined by
\begin{equation}\label{equ AT}
	\mathcal A_{\mathcal T}
	=\left\{\begin{pmatrix}\lambda&0\\0&\lambda I+T\end{pmatrix}
	\colon\lambda\in\mathbb C,~T\in\mathcal T\right\}.
\end{equation}
For simplicity, write $\mathcal H_1=\mathbb Ce$, $\mathcal H_2=\ell^2(\mathbb Z)$, and $\mathcal H=\mathcal H_1\oplus\mathcal H_2$, where $e=(1,0)$ is a unit vector.
Let $E$ be the projection onto $\mathcal H_1$.
We identify $e_n$ with $(0,e_n)$ for every $n\in\mathbb Z$.
For $c\in\mathbb C$ and $n\in\mathbb Z$, let $E_n(c)$ be the projection onto
\begin{equation*}
	\mathbb C(ce+e_n)\oplus\overline{\operatorname{span}}\{e_j\colon j\leqslant n-1\}.
\end{equation*}
Write $E_n=E_n(0)$.
Then $E_n$ is the projection onto $\overline{\operatorname{span}}\{e_j\colon j\leqslant n\}$.

For vectors $x,y\in\mathcal H$, let $x\,\hat\otimes\,y$ be the operator defined by $(x\,\hat\otimes\,y)\xi=\langle\xi,y\rangle x$.
The following lemma shows that the augmented triangular algebra has scalar diagonal and exactly two nontrivial reducing subspaces.

\begin{lemma}\label{lem AT-commutant}
The augmented triangular algebra $\mathcal A_{\mathcal T}$ satisfies
\begin{equation*}
	\Delta(\mathcal A_{\mathcal T})=\mathbb CI,
	\qquad
	\mathcal A_{\mathcal T}'=\mathbb CE+\mathbb C(I-E).
\end{equation*}
In particular, $W^*(\mathcal A_{\mathcal T})=\mathbb C\oplus\mathcal B(\ell^2(\mathbb Z))$.
\end{lemma}

\begin{proof}
Since $\mathcal T\cap\mathcal T^*=\{0\}$, we have $\Delta(\mathcal A_{\mathcal T})=\mathbb CI$.
Clearly, $\mathbb CE+\mathbb C(I-E)\subseteq\mathcal A_{\mathcal T}'$.
Let $X\in\mathcal A_{\mathcal T}'$.
For every $m,n\in\mathbb Z$ with $m<n$, we have $e_m\,\hat\otimes\,e_n\in\mathcal A_{\mathcal T}$ and
\begin{equation*}
	X(e_m\,\hat\otimes\,e_n)
	=(e_m\,\hat\otimes\,e_n)X.
\end{equation*}
It follows that
\begin{equation*}
	Xe_m=\langle Xe_n,e_n\rangle e_m,
	\qquad
	X^*e_n=\langle X^*e_m,e_m\rangle e_n.
\end{equation*}
Consequently, there exists a scalar $\lambda\in\mathbb C$ such that
$Xe_n=\lambda e_n$ and $X^*e_n=\overline{\lambda}e_n$
for every $n\in\mathbb Z$.
Hence $X\in\mathbb CE+\mathbb C(I-E)$.
Since $\mathcal A_{\mathcal T}'$ is self-adjoint, the last assertion follows from von Neumann's bicommutant theorem.
\end{proof}

We next determine the invariant projection lattice of the augmented triangular algebra.

\begin{lemma}\label{lem AT-lattice}
Let $\mathcal S_n=\{E_n(c)\colon c\in\mathbb C\}\cup\{E+E_{n-1}\}$ for $n\in\mathbb Z$.
Then
\begin{equation*}
	\operatorname{Lat}\mathcal A_{\mathcal T}
	=\{0,E,I-E,I\}\sqcup
	\bigsqcup_{n\in\mathbb Z}\mathcal S_n.
\end{equation*}
\end{lemma}

\begin{proof}
Let $X=\begin{pmatrix}\lambda&0\\0&\lambda I+T\end{pmatrix}\in\mathcal A_{\mathcal T}$.
For every $c\in\mathbb C$ and $n\in\mathbb Z$, we have
\begin{equation*}
	X(ce+e_n)=\lambda(ce+e_n)+Te_n.
\end{equation*}
Since $T$ is strictly upper triangular, we have
\begin{equation*}
	Te_n\in E_{n-1}\mathcal H,
	\qquad
	XE_{n-1}\mathcal H\subseteq E_{n-1}\mathcal H.
\end{equation*}
It follows that $E_n(c)\in\operatorname{Lat}\mathcal A_{\mathcal T}$.
Clearly, $0,E,I-E,I,E+E_n\in\operatorname{Lat}\mathcal A_{\mathcal T}$.

Conversely, let $P\in\operatorname{Lat}\mathcal A_{\mathcal T}$ and let $\Lambda=\{n\in\mathbb Z\colon Pe_n\ne0\}$.
If $\Lambda=\varnothing$, then $P\leqslant E$, and hence $P=0$ or $P=E$.
Suppose that $\Lambda\ne\varnothing$.
For every $n\in\Lambda$, we have $\langle Pe_n,e_n\rangle=\|Pe_n\|^2>0$.
Since $e_m\,\hat\otimes\,e_n\in\mathcal A_{\mathcal T}$ for every $m<n$, we obtain
\begin{equation*}
	\langle Pe_n,e_n\rangle e_m=(e_m\,\hat\otimes\,e_n)Pe_n\in P\mathcal H.
\end{equation*}
It follows that $E_{n-1}\leqslant P$ for every $n\in\Lambda$.
If $\Lambda$ is unbounded above, then $I-E\leqslant P$, and hence $P=I-E$ or $P=I$.
If $n=\max\Lambda<\infty$, then
\begin{equation*}
	E_{n-1}\mathcal H\subseteq P\mathcal H
	\subseteq E_{n-1}\mathcal H
	\oplus\mathbb Ce\oplus\mathbb Ce_n.
\end{equation*}
Since $Pe_n\ne0$, we have either $P=E+E_n$ or
\begin{equation*}
	P\mathcal H\ominus E_{n-1}\mathcal H
	=\mathbb C(ce+e_n)
\end{equation*}
for some $c\in\mathbb C$.
In the latter case, $P=E_n(c)$.
This completes the proof.
\end{proof}

\begin{remark}\label{rem AT-lattice}
For every $n\in\mathbb Z$, the interval $[E_{n-1},E+E_n]$ in $\operatorname{Lat}\mathcal A_{\mathcal T}$ is isomorphic to the projection lattice of $M_2(\mathbb C)$.
In particular, $\operatorname{Lat}\mathcal A_{\mathcal T}$ is nondistributive.
Moreover, in the operator norm topology, we have
\begin{equation*}
	\mathcal S_n=[E_{n-1},E+E_n]
	\setminus\{E_{n-1},E+E_n\}
	\cong\mathbb CP^1\cong S^2.
\end{equation*}
It is routine to verify that $\|P-Q\|=1$ whenever $P\in\mathcal S_n$ and $Q\in\operatorname{Lat}\mathcal A_{\mathcal T}\setminus\mathcal S_n$.
Consequently, $\operatorname{Lat}\mathcal A_{\mathcal T}$ has exactly four isolated points $0,E,I-E,I$ and countably infinitely many nontrivial connected components $\mathcal S_n$, $n\in\mathbb Z$, each homeomorphic to $S^2$.
In particular, $\operatorname{Lat}\mathcal A_{\mathcal T}$ is separable in the operator norm topology.
\end{remark}

The following lemma shows that the augmented triangular algebra can be recovered from a countable family of invariant projections.
This observation is crucial in establishing its KS maximality.

\begin{lemma}\label{lem AT-recovery}
For every sequence $\{c_n\}_{n\in\mathbb Z}$ of nonzero scalars,
we have
\begin{equation*}
	\mathcal A_{\mathcal T}
	=\operatorname{Alg}\{E_n(c_n)\colon n\in\mathbb Z\}.
\end{equation*}
\end{lemma}

\begin{proof}
By \cref{lem AT-lattice}, we have
\begin{equation*}
	\mathcal A_{\mathcal T}\subseteq\operatorname{Alg}\{E_n(c_n)\colon n\in\mathbb Z\}.
\end{equation*}
Conversely, let $X\in\operatorname{Alg}\{E_n(c_n)\colon n\in\mathbb Z\}$.
Since $c_n\ne0$ for every $n\in\mathbb Z$, we have
\begin{equation*}
	E_n=E_{n+1}(c_{n+1})\wedge E_{n+2}(c_{n+2}),
	\qquad
	E=\bigwedge_{n\in\mathbb Z}\bigl(E_n\vee E_n(c_n)\bigr).
\end{equation*}
Thus, $E,E_n\in\operatorname{Lat}\{X\}$ for every $n\in\mathbb Z$.
Write $Xe=\lambda e$ for some $\lambda\in\mathbb C$.
Since
\begin{equation*}
	Xe_n\in E_n\mathcal H,
	\qquad
	c_n\lambda e+Xe_n\in E_n(c_n)\mathcal H,
\end{equation*}
we obtain $Xe_n-\lambda e_n\in E_{n-1}\mathcal H$.
Consequently, $X\in\mathcal A_{\mathcal T}$.
\end{proof}

We are now ready to show that the augmented triangular algebra is a counterexample to Conjecture 1 of Ge and Yuan \cite{GY-10-I}.

\begin{proposition}\label{prop AT-reducible}
The augmented triangular algebra $\mathcal A_{\mathcal T}$ is a reducible KS-algebra with scalar diagonal.
\end{proposition}

\begin{proof}
By \cref{lem AT-commutant,lem AT-recovery}, $\mathcal A_{\mathcal T}$ is a reducible reflexive algebra with scalar diagonal.
Let $\mathcal A$ be a reflexive algebra in $\mathcal B(\mathcal H)$ such that $\mathcal A\supseteq\mathcal A_{\mathcal T}$ and $\Delta(\mathcal A)=\mathbb CI$.
We will show that $\mathcal A=\mathcal A_{\mathcal T}$.

Fix $n\in\mathbb Z$ and let $Q_n$ be the projection onto $\mathbb Ce_n$.
Since $\Delta(\mathcal A)=\mathbb CI$, we have $Q_n\notin\mathcal A$.
By the reflexivity of $\mathcal A$, there exists $P\in\operatorname{Lat}\mathcal A\subseteq\operatorname{Lat}\mathcal A_{\mathcal T}$ such that
\begin{equation*}
	(I-P)Q_nP\ne0.
\end{equation*}
By \cref{lem AT-lattice}, the only projections in $\operatorname{Lat}\mathcal A_{\mathcal T}$ which do not commute with $Q_n$ are $E_n(c)$ with $c\ne0$.
Consequently, for every $n\in\mathbb Z$, there exists a nonzero scalar $c_n$ such that $E_n(c_n)\in\operatorname{Lat}\mathcal A$.
By \cref{lem AT-recovery}, we have
\begin{equation*}
	\mathcal A\subseteq
	\operatorname{Alg}\{E_n(c_n)\colon n\in\mathbb Z\}
	=\mathcal A_{\mathcal T}.
\end{equation*}
Therefore, $\mathcal A_{\mathcal T}=\mathcal A$.
It follows that $\mathcal A_{\mathcal T}$ is a KS-algebra.
\end{proof}

We next extend the above construction to arbitrary infinite-dimensional Hilbert spaces by taking tensor products.

\begin{corollary}\label{cor infinite}
Every infinite-dimensional Hilbert space admits a reducible KS-algebra.
\end{corollary}

\begin{proof}
Every infinite-dimensional Hilbert space is unitarily equivalent to $\mathcal H\otimes\mathcal G$ for the above $\mathcal H=\mathcal H_1\oplus\mathcal H_2$ and some nonzero Hilbert space $\mathcal G$.
By \cref{prop AT-reducible} and \cite[Remark~5.0.3]{Ravichandran-09} (see also \cref{lem amplification}), $\mathcal A_{\mathcal T}\,\overline{\otimes}\,\mathcal B(\mathcal G)$ is a KS-algebra.
Clearly, it is reduced by $\mathcal H_1\otimes\mathcal G$.
\end{proof}

\begin{remark}\label{rem infinite}
Every infinite-dimensional Hilbert space admits a reducible KS-algebra with scalar diagonal.
Indeed, let $\Lambda$ be a well-ordered set of cardinality equal to the dimension of the underlying Hilbert space and equip $\Gamma=\Lambda\times\mathbb Z$ with the lexicographic order.
Then the underlying Hilbert space is unitarily equivalent to $\mathbb C\oplus\ell^2(\Gamma)$.
Define $\mathcal T_\Gamma$ and $\mathcal A_{\mathcal T_\Gamma}$ as in \eqref{equ AT}, with $\mathbb Z$ replaced by $\Gamma$.
Since every element of $\Gamma$ has an immediate predecessor and an immediate successor, the argument in \cref{lem AT-recovery} remains valid.
Moreover, for every $\gamma\in\Gamma$, let $Q_\gamma$ be the projection onto $\mathbb Ce_\gamma$.
The same rank-one operator argument as in the proof of \cref{lem AT-lattice} shows that the only projections in $\operatorname{Lat}\mathcal A_{\mathcal T_\Gamma}$ which do not commute with $Q_\gamma$ are $E_\gamma(c)$ with $c\ne0$.
The conclusion now follows from the proof of \cref{prop AT-reducible}.
\end{remark}

\subsection{Finite-dimensional reducing subspaces}
\label{subsec finite-dim}

The main purpose of this subsection is to prove \cref{prop criterion}, which provides a general criterion concerning reducing projections of KS-algebras.

Let $\mathcal A\subseteq\mathcal B(\mathcal H)$ be a reflexive algebra and $E$ a projection in $W^*(\mathcal A)'$.
Suppose that there are nonzero finite-rank projections $P_1,P_2$ satisfying
\begin{equation*}
	P_1\in\operatorname{Lat}\mathcal A,\quad P_2\in\operatorname{Lat}\mathcal A^*,
	\qquad
	P_1\leqslant E,\quad P_2\leqslant I-E.
\end{equation*}
We may assume that $P_1$ has minimal positive rank among all projections in $\operatorname{Lat}\mathcal A$ dominated by $E$ and that $P_2$ has minimal positive rank among all projections in $\operatorname{Lat}\mathcal A^*$ dominated by $I-E$.
Let
\begin{equation*}
	\mathcal L_0=\{Q\in\operatorname{Lat}\mathcal A\colon P_1\leqslant Q~\text{or}~Q\leqslant I-P_2\}.
\end{equation*}
Since $\mathcal L_0\subseteq\operatorname{Lat}\mathcal A$ and $E,P_1,I-P_2\in\mathcal L_0$, we have $\Delta(\mathcal A)\subseteq\mathcal L_0'\subseteq\{E,P_1,P_2\}'$.
Observe that
\begin{equation*}
	\mathcal L_0=\operatorname{Lat}\mathcal A\cap
	\operatorname{Lat}\bigl(P_1\mathcal B(\mathcal H)P_2\bigr).
\end{equation*}
In particular, $P_1\mathcal B(\mathcal H)P_2\subseteq\operatorname{Alg}\mathcal L_0$.
The following lemma shows that only finitely many additional invariant projections are needed to recover the diagonal of $\mathcal A$.

\begin{lemma}\label{lem finite-family}
Under the above assumptions, $\Delta(\mathcal A)$ has finite codimension in $\mathcal L_0'$.
If $\Delta(\mathcal A)\ne\mathcal L_0'$, then there are finitely many projections $\{Q_j\}_{j=1}^m\subseteq\operatorname{Lat}\mathcal A\setminus\mathcal L_0$ such that
\begin{equation}\label{eq finite}
	\Delta(\mathcal A)=\mathcal L_0'\cap\{Q_1,Q_2,\ldots,Q_m\}'
\end{equation}
and $(I-Q_j)\mathcal L_0'Q_j\ne\{0\}$ for every $1\leqslant j\leqslant m$.
\end{lemma}

\begin{proof}
Let $\mathcal I=\{X\in\mathcal L_0'\colon XP_1=XP_2=0\}$.
Since $\mathcal L_0'\subseteq\{P_1,P_2\}'$, we have
\begin{equation*}
	\mathcal I=\mathcal I^*,
	\qquad
	\dim(\mathcal L_0'/\mathcal I)
	\leqslant(\operatorname{rank}P_1)^2
	+(\operatorname{rank}P_2)^2<\infty.
\end{equation*}
For $Q\in\operatorname{Lat}\mathcal A$, let $F_1=Q\vee P_1$ and $F_2=Q\wedge(I-P_2)$.
Since $P_1,I-P_2\in\operatorname{Lat}\mathcal A$, it follows from the definition of $\mathcal L_0$ that $F_1,F_2\in\mathcal L_0$.
Moreover, since $P_1$ has finite rank, we have $F_1\mathcal H=Q\mathcal H+P_1\mathcal H$.
Let $X\in\mathcal I$.
Since $XF_1=F_1X$, $XP_2=P_2X=0$, and $P_1\leqslant I-P_2$, we obtain
\begin{equation*}
	XQ\mathcal H
	\subseteq F_1\mathcal H\cap(I-P_2)\mathcal H
	=(Q\mathcal H+P_1\mathcal H)\cap(I-P_2)\mathcal H
	=F_2\mathcal H+P_1\mathcal H.
\end{equation*}
On the other hand, since $XF_2=F_2X$ and $P_1X=XP_1=0$, we have
\begin{equation*}
	X(Q-F_2)\mathcal H\subseteq(F_2\mathcal H+P_1\mathcal H)^\perp.
\end{equation*}
Thus, $X(Q-F_2)=0$.
Since $\mathcal I=\mathcal I^*$, we also have $(Q-F_2)X=0$.
It follows that
\begin{equation*}
	XQ=XF_2=F_2X=QX\qquad(X\in\mathcal I,~Q\in\operatorname{Lat}\mathcal A).
\end{equation*}
By the reflexivity of $\mathcal A$, we obtain $\mathcal I\subseteq(\operatorname{Lat}\mathcal A)'=\Delta(\mathcal A)\subseteq\mathcal L_0'$.
Consequently, $\Delta(\mathcal A)$ has finite codimension in $\mathcal L_0'$.

Suppose now that $\Delta(\mathcal A)\ne\mathcal L_0'$.
Since $\Delta(\mathcal A)$ has finite codimension in $\mathcal L_0'$ and
\begin{equation*}
	\Delta(\mathcal A)
	=\mathcal L_0'\cap(\operatorname{Lat}\mathcal A\setminus\mathcal L_0)',
\end{equation*}
there are finitely many projections $\{Q_j\}_{j=1}^m\subseteq\operatorname{Lat}\mathcal A\setminus\mathcal L_0$ satisfying \eqref{eq finite}.
We may assume that $m$ is minimal.
Then $\mathcal L_0'\nsubseteq\{Q_j\}'$ for every $1\leqslant j\leqslant m$.
Since $\mathcal L_0'$ is self-adjoint, it follows that $(I-Q_j)\mathcal L_0'Q_j\ne\{0\}$.
\end{proof}

The next lemma provides a simultaneous rank-one correction for the projections obtained in \cref{lem finite-family}.

\begin{lemma}\label{lem common-correction}
Let $Q_j\in\operatorname{Lat}\mathcal A\setminus\mathcal L_0$ satisfy $(I-Q_j)\mathcal L_0'Q_j\ne\{0\}$ for $1\leqslant j\leqslant m$.
Then there exist an operator $Y\in\operatorname{Alg}\mathcal L_0\cap\{E\}'$, a rank-one operator $T\in P_1\mathcal B(\mathcal H)P_2$, and nonzero scalars $\{\gamma_j\}_{j=1}^m$ such that
\begin{equation*}
	(I-Q_j)(Y-\gamma_jT)Q_j=0\qquad(1\leqslant j\leqslant m).
\end{equation*}
\end{lemma}

\begin{proof}
Since a complex vector space cannot be covered by finitely many
proper linear subspaces, there exists $X\in\mathcal L_0'$ such that
\begin{equation*}
	(I-Q_j)XQ_j\ne0\qquad(1\leqslant j\leqslant m).
\end{equation*}
Fix $1\leqslant j\leqslant m$.
Since $Q_j\vee P_1,Q_j\wedge(I-P_2)\in\mathcal L_0$, we have
\begin{equation*}
	XQ_j\mathcal H\subseteq Q_j\mathcal H+P_1\mathcal H,
	\qquad
	X(Q_j\mathcal H\cap\ker P_2)\subseteq Q_j\mathcal H.
\end{equation*}
In particular, $P_2\xi\mapsto(I-Q_j)X\xi$ is a well-defined linear map from $P_2Q_j\mathcal H$ into $(I-Q_j)P_1\mathcal H$.
Let $\{\xi_k\}_{k=1}^r\subseteq Q_j\mathcal H$ be vectors such that $\{P_2\xi_k\}_{k=1}^r$ is a linear basis of $P_2Q_j\mathcal H$.
For every $1\leqslant k\leqslant r$, choose $\eta_k\in P_1\mathcal H$
such that
\begin{equation*}
	(I-Q_j)\eta_k=(I-Q_j)X\xi_k.
\end{equation*}
Define $T_j$ linearly on $P_2Q_j\mathcal H$ by $T_jP_2\xi_k=\eta_k$ for $1\leqslant k\leqslant r$ and extend $T_j$ by zero on $(P_2Q_j\mathcal H)^\perp$.
It is clear that $T_j\in P_1\mathcal B(\mathcal H)P_2$ and
\begin{equation*}
	(I-Q_j)(X-T_j)Q_j=0.
\end{equation*}
Since $(I-Q_j)XQ_j\ne0$, we have $T_j\ne0$ for every $1\leqslant j\leqslant m$.
Consequently, we may choose $x_2\in P_2\mathcal H$ such that $T_jx_2\ne0$ for every $1\leqslant j\leqslant m$ and then choose $x_1\in P_1\mathcal H$ such that
\begin{equation*}
	\gamma_j=\langle T_jx_2,x_1\rangle\ne0
	\qquad(1\leqslant j\leqslant m).
\end{equation*}
By the minimality of the ranks of $P_1$ and $P_2$, the restrictions of $\mathcal A$ to $P_1\mathcal H$ and of $\mathcal A^*$ to $P_2\mathcal H$ have no nontrivial invariant subspaces.
By Burnside's theorem \cite{LR-04}, we have
\begin{equation*}
	\mathcal AP_1=P_1\mathcal B(\mathcal H)P_1,\qquad
	\mathcal A^*P_2=P_2\mathcal B(\mathcal H)P_2.
\end{equation*}
Hence there exist $A,B\in\mathcal A$ such that $AP_1=x_1\,\hat\otimes\,x_1$ and $B^*P_2=x_2\,\hat\otimes\,x_2$.
Let
\begin{equation*}
	Y=AXB,\qquad T=x_1\,\hat\otimes\,x_2.
\end{equation*}
Clearly, $T$ is a rank-one operator in $P_1\mathcal B(\mathcal H)P_2$.
Since $\mathcal A,\mathcal L_0'\subseteq\operatorname{Alg}\mathcal L_0\cap\{E\}'$, it follows that $Y\in\operatorname{Alg}\mathcal L_0\cap\{E\}'$.
Moreover, for every $1\leqslant j\leqslant m$, we have
\begin{equation*}
	AT_jB=(x_1\,\hat\otimes\,x_1)T_j(x_2\,\hat\otimes\,x_2)
	=\langle T_jx_2,x_1\rangle T=\gamma_jT.
\end{equation*}
Since $Q_j\in\operatorname{Lat}\mathcal A$, it follows that
\begin{equation*}
	(I-Q_j)(Y-\gamma_jT)Q_j=(I-Q_j)A(X-T_j)BQ_j=0
\end{equation*}
for every $1\leqslant j\leqslant m$.
This completes the proof.
\end{proof}

We now use the preceding two lemmas to modify finitely many invariant projections while preserving the von Neumann algebra generated by the entire family.

\begin{proposition}\label{prop criterion}
Let $\mathcal A\subseteq\mathcal B(\mathcal H)$ be a KS-algebra and let $E\in W^*(\mathcal A)'$ be a projection.
Then there do not exist nonzero finite-rank projections $P_1,P_2$ satisfying
\begin{equation*}
	P_1\in\operatorname{Lat}\mathcal A,\quad P_2\in\operatorname{Lat}\mathcal A^*,\qquad
	P_1\leqslant E,\quad P_2\leqslant I-E.
\end{equation*}
\end{proposition}

\begin{proof}
Suppose to the contrary that such $P_1$ and $P_2$ exist.
We may assume that $P_1$ and $P_2$ have minimal positive ranks.
Since $E\in\mathcal A'$, we have $P_1\mathcal AP_2=\{0\}$.
On the other hand, $\operatorname{Alg}\mathcal L_0$ contains both
$\mathcal A$ and $P_1\mathcal B(\mathcal H)P_2$.
Thus, $\mathcal A\subsetneq\operatorname{Alg}\mathcal L_0$.
By the KS maximality of $\mathcal A$, we obtain $\Delta(\mathcal A)\ne\mathcal L_0'$.

Let $\{Q_j\}_{j=1}^m$ be as in \cref{lem finite-family} and let $Y,T,\{\gamma_j\}_{j=1}^m$ be as in \cref{lem common-correction}.
For $1\leqslant j\leqslant m$, let $S_j=E-\gamma_j(I-E)$ and let $R_j$ be the projection onto $S_jQ_j\mathcal H$.
Since $S_j\in\mathcal A'$ is invertible, we have $R_j\in\operatorname{Lat}\mathcal A$.
Let
\begin{equation*}
	\mathcal L=\mathcal L_0\cup\{R_1,R_2,\ldots,R_m\}.
\end{equation*}
Since $E\in\mathcal L_0$, every operator in $\mathcal L_0'$ commutes with $S_j$ and $S_j^*$.
Thus, for every $Z\in\mathcal L_0'$, both $Z$ and $Z^*$ leave $S_jQ_j\mathcal H$ invariant if and only if both leave $Q_j\mathcal H$ invariant.
It follows that
\begin{equation*}
	\mathcal L_0'\cap\{R_j\}'
	=\mathcal L_0'\cap\{Q_j\}'
	\qquad(1\leqslant j\leqslant m).
\end{equation*}
Consequently, by \eqref{eq finite}, we have
\begin{equation*}
	\mathcal L'
	=\mathcal L_0'\cap\{Q_1,Q_2,\ldots,Q_m\}'
	=\Delta(\mathcal A).
\end{equation*}
By the KS maximality of $\mathcal A$, we obtain $\mathcal A=\operatorname{Alg}\mathcal L$.

Since $YE=EY$ and $T=ET(I-E)$, we have $S_j^{-1}(Y+T)S_j=Y-\gamma_jT$.
It follows from \cref{lem common-correction} that $(I-R_j)(Y+T)R_j=0$ for every $1\leqslant j\leqslant m$.
Since $Y,T\in\operatorname{Alg}\mathcal L_0$, we obtain
\begin{equation*}
	Y+T\in\operatorname{Alg}\mathcal L=\mathcal A.
\end{equation*}
This contradicts $E(Y+T)(I-E)=T\ne0$.
\end{proof}

As an immediate consequence of \cref{prop criterion}, we obtain the following uniqueness result.

\begin{corollary}\label{cor finite-reducing}
Let $\mathcal A\subseteq\mathcal B(\mathcal H)$ be a KS-algebra.
Then $\mathcal A$ has at most one nonzero finite-dimensional reducing subspace.
\end{corollary}

\begin{proof}
Suppose that $P,Q\in W^*(\mathcal A)'$ are two distinct nonzero finite-rank projections.
We may assume that $Q\nleqslant P$.
Then $(P\vee Q)-P$ is a nonzero finite-rank projection in $W^*(\mathcal A)'$ orthogonal to $P$.
This contradicts \cref{prop criterion}.
\end{proof}

\subsection{Proof of the main theorem and dimension estimates}

We are now ready to prove the main theorem.

\begin{proof}[Proof of \cref{thm irreducible}]
By \cref{cor infinite}, it suffices to consider the case where $\mathcal H$ is finite dimensional.
Since $\mathcal H$ itself is a reducing subspace of every KS-algebra on $\mathcal H$, the conclusion follows immediately from \cref{cor finite-reducing}.
\end{proof}

A finite-dimensional operator algebra may act on an infinite-dimensional Hilbert space.
The following proposition shows that this cannot happen for KS-algebras.

\begin{proposition}\label{prop finite}
Let $\mathcal A\subseteq\mathcal B(\mathcal H)$ be a finite-dimensional KS-algebra.
Then $\mathcal H$ is finite dimensional and $\dim\mathcal H\leqslant4(\dim\mathcal A)^2-\dim\mathcal A$.
\end{proposition}

\begin{proof}
Let $m=\dim\mathcal A<\infty$.
For every $x\in\mathcal H$, let $P_x$ be the projection onto $\mathcal Ax$.
Fix a nonzero vector $\xi\in\mathcal H$ and let
\begin{equation*}
	P=P_\xi,
	\qquad
	\mathcal L_0=\{Q\in\operatorname{Lat}\mathcal A\colon P\leqslant Q\}.
\end{equation*}
For every $x\in\mathcal H$, the projection onto $P\mathcal H+P_x\mathcal H$ belongs to $\mathcal L_0$.
It follows that
\begin{equation*}
	\mathcal L_0'x\subseteq P\mathcal H+P_x\mathcal H,
	\qquad
	\dim\mathcal L_0'x\leqslant2m.
\end{equation*}
Let $Q_1,Q_2,\ldots,Q_k$ be mutually orthogonal nonzero projections in $\mathcal L_0'$.
Choose $x\in\mathcal H$ such that $Q_jx\ne0$ for every $1\leqslant j\leqslant k$.
Since $Q_1x,Q_2x,\ldots,Q_kx$ are mutually orthogonal nonzero vectors in $\mathcal L_0'x$, we have $k\leqslant2m$.
It follows that $\mathcal L_0'$ is a finite-dimensional von Neumann algebra and we can write
\begin{equation*}
	\mathcal L_0'\simeq\bigoplus_{j=1}^s M_{d_j}(\mathbb C),
	\qquad
	\sum_{j=1}^s d_j\leqslant2m.
\end{equation*}
For every finite-dimensional $*$-algebra $\mathcal D\simeq\bigoplus_{j=1}^t M_{n_j}(\mathbb C)$, let
\begin{equation*}
	\ell(\mathcal D)=\sum_{j=1}^t(2n_j-1).
\end{equation*}
By \cite[Lemma~3.5]{JR-18}, every descending chain of unital $*$-subalgebras
\begin{equation*}
	\mathcal D=\mathcal D_0\supsetneq\mathcal D_1
	\supsetneq\cdots\supsetneq\mathcal D_k=\mathbb CI
\end{equation*}
satisfies $k\leqslant\ell(\mathcal D)-1$.
For example, $\ell(M_3(\mathbb C))=5$ and
\begin{equation*}
	M_3(\mathbb C)\supsetneq M_2(\mathbb C)\oplus\mathbb C\supsetneq\mathbb C^3\supsetneq\mathbb C^2\supsetneq\mathbb C.
\end{equation*}
Since $Q=\bigvee_{x\in Q\mathcal H}P_x$ for every $Q\in\operatorname{Lat}\mathcal A$, the reflexivity of $\mathcal A$ implies that
\begin{equation*}
	\mathcal A=\operatorname{Alg}\{P_x\colon x\in\mathcal H\}.
\end{equation*}
Consequently, we have
\begin{equation*}
	\Delta(\mathcal A)
	=\{P_x\colon x\in\mathcal H\}'
	=(\operatorname{Lat}\mathcal A)'
	\subseteq\mathcal L_0'.
\end{equation*}
Since $\ell(\mathcal L_0')=\sum_{j=1}^s(2d_j-1)\leqslant4m-1$, there exist vectors $x_1,x_2,\ldots,x_r\in\mathcal H$ with $r\leqslant4m-2$ such that
\begin{equation*}
	\Delta(\mathcal A)
	=\mathcal L_0'\cap\{P_{x_1},P_{x_2},\ldots,P_{x_r}\}'.
\end{equation*}
By the KS maximality of $\mathcal A$, we obtain
\begin{equation*}
	\mathcal A
	=\operatorname{Alg}\bigl(\mathcal L_0\cup
	\{P_{x_1},P_{x_2},\ldots,P_{x_r}\}\bigr).
\end{equation*}
Let $F=\bigvee_{i=1}^r P_{x_i}$.
Then $\operatorname{rank}F\leqslant rm$.
Since every operator in $P\mathcal B(\mathcal H)(I-F)$ has range contained in $P\mathcal H$ and vanishes on $F\mathcal H$, we have
\begin{equation*}
	P\mathcal B(\mathcal H)(I-F)\subseteq\mathcal A.
\end{equation*}
Since $P\ne0$, it follows that $\operatorname{rank}(I-F)\leqslant m$.
Consequently, we obtain
\begin{equation*}
	\dim\mathcal H
	=\operatorname{rank}F+\operatorname{rank}(I-F)
	\leqslant rm+m
	\leqslant4m^2-m.
\end{equation*}
This completes the proof.
\end{proof}

Dong and Wang \cite[Theorem~2.5 and Corollary~2.10]{DW-13} classified KS-algebras with scalar diagonal in $M_2(\mathbb C)$ up to unitary equivalence.
Recently, Yuan \cite[Theorem~1.1]{Yuan-26} proved that $M_n(\mathbb C)$ contains no abelian KS-algebra for $n\geqslant3$.
Combining these results with \cref{prop finite}, we obtain the following classification of finite-dimensional abelian KS-algebras.
For completeness, we include an elementary proof of the two-dimensional case.

\begin{corollary}\label{cor abelian}
Every finite-dimensional abelian KS-algebra on a nonzero Hilbert space is unitarily equivalent to $\mathbb C$ acting on $\mathbb C$ or to one of the algebras
\begin{equation*}
	\mathcal A_t=\left\{\begin{pmatrix}
		a&t(b-a)\\
		0&b
	\end{pmatrix}\colon a,b\in\mathbb C\right\}
	\qquad(t>0)
\end{equation*}
acting on $\mathbb C^2$.
Moreover, distinct parameters give unitarily inequivalent algebras.
\end{corollary}

\begin{proof}
Let $\mathcal A\subseteq\mathcal B(\mathcal H)$ be a finite-dimensional abelian KS-algebra.
By \cref{prop finite} and Yuan's result \cite{Yuan-26}, we have $\dim\mathcal H\leqslant2$.
Since the one-dimensional case is immediate, we may assume that $\dim\mathcal H=2$.
We refer to a one-dimensional invariant subspace as an invariant line.

If $\mathcal A$ has at most one invariant line, then its reflexivity implies that it is either $M_2(\mathbb C)$ or, up to unitary equivalence, the full upper triangular algebra.
Both are nonabelian.
If $\mathcal A$ has at least three invariant lines, then every member of $\mathcal A$ is scalar, contradicting \cref{thm irreducible}.
Thus, $\mathcal A$ has exactly two invariant lines.
They cannot be orthogonal, again by \cref{thm irreducible}.
Choosing a suitable orthonormal basis $\{e_1,e_2\}$, we may write these two invariant lines as
\begin{equation*}
	\mathbb Ce_1,\qquad \mathbb C(te_1+e_2)
\end{equation*}
for some $t>0$.
By reflexivity, we obtain $\mathcal A=\mathcal A_t$ relative to this basis.

Conversely, fix $t>0$ and let $P_1,P_2$ be the projections onto $\mathbb Ce_1$ and $\mathbb C(te_1+e_2)$, respectively.
Then $\mathcal A_t$ is abelian and $\mathcal A_t=\operatorname{Alg}\{P_1,P_2\}$.
In particular, $\mathcal A_t$ is reflexive.
Since every member of $\mathcal A_t$ with $a\ne b$ has exactly two invariant lines, we have
\begin{equation*}
	\operatorname{Lat}\mathcal A_t=\{0,P_1,P_2,I\}.
\end{equation*}
Since $P_1$ and $P_2$ do not commute, we obtain
\begin{equation*}
	\Delta(\mathcal A_t)=\{P_1,P_2\}'=\mathbb CI.
\end{equation*}
Let $\mathcal B$ be a reflexive algebra properly containing $\mathcal A_t$.
Then $\operatorname{Lat}\mathcal B\subsetneq\operatorname{Lat}\mathcal A_t$, and hence $\mathcal B$ has at most one invariant line.
It follows that $\Delta(\mathcal B)\ne\mathbb CI$.
Therefore, $\mathcal A_t$ is a KS-algebra for every $t>0$.

Finally, the cosine of the angle between the two invariant lines of $\mathcal A_t$ is
\begin{equation*}
	\frac{|\langle e_1,te_1+e_2\rangle|}{\|te_1+e_2\|}
	=\frac{t}{\sqrt{1+t^2}}.
\end{equation*}
Since this quantity is invariant under unitary equivalence and strictly increasing in $t$, distinct parameters give unitarily inequivalent algebras.
\end{proof}

\section{Reducing projections and similarity}
\label{sec similarity}

In this section, we investigate the reducing projections of KS-algebras and establish several sufficient conditions for irreducibility.
We then prove \cref{thm amplification} and discuss its applications.

\subsection{Reducing projections of KS-algebras}
\label{subsec reducing}

We first show that a nontrivial reducing projection allows us to enlarge a reflexive algebra without changing its diagonal.
A related construction was used by He, Liu, and An \cite[proof of Theorem~2.2]{HLA-26} in their study of distributive KS-lattices.

\begin{lemma}\label{lem extension}
Let $\mathcal A\subseteq\mathcal B(\mathcal H)$ be a reflexive algebra, let $E\in W^*(\mathcal A)'$ be a nontrivial projection, and let
\begin{equation*}
	\mathcal B=\mathcal A+E\mathcal B(\mathcal H)(I-E).
\end{equation*}
Then $\mathcal B$ is a weak-operator closed algebra with $\mathcal B\supsetneq\mathcal A$ and $\Delta(\mathcal B)=\Delta(\mathcal A)$.
Moreover, $\mathcal B$ is reflexive if and only if $E\in\mathcal A$.
\end{lemma}

\begin{proof}
Since $E\in\mathcal A'$, it is clear that $\mathcal B$ is an algebra properly containing $\mathcal A$.
With respect to the decomposition $\mathcal H=E\mathcal H\oplus(I-E)\mathcal H$, every operator in $\mathcal A$ is block diagonal and every operator in $\mathcal B$ is upper triangular.
It follows that $\mathcal B$ is weak-operator closed and $\Delta(\mathcal B)=\Delta(\mathcal A)$.
Observe that
\begin{equation*}
	\operatorname{Lat}\mathcal B
	=\{P\in\operatorname{Lat}\mathcal A\colon
	P\leqslant E~\text{or}~E\leqslant P\}.
\end{equation*}
In particular, $E\in(\operatorname{Lat}\mathcal B)'$.
If $\mathcal B$ is reflexive, then $E\in\Delta(\mathcal B)=\Delta(\mathcal A)$.
Conversely, suppose that $E\in\mathcal A$.
Let $X\in\operatorname{Alg}\operatorname{Lat}\mathcal B$.
Since $E\in\operatorname{Lat}\mathcal B$, we have $(I-E)XE=0$.
For every $P\in\operatorname{Lat}\mathcal A$, since $EP=PE$,
we have
\begin{equation*}
	EP,\quad E+(I-E)P\in\operatorname{Lat}\mathcal B.
\end{equation*}
It follows that
\begin{equation*}
	EXE+(I-E)X(I-E)
	\in\operatorname{Alg}\operatorname{Lat}\mathcal A
	=\mathcal A.
\end{equation*}
Consequently, $X\in\mathcal B$.
Thus, $\mathcal B$ is reflexive.
\end{proof}

Let $\overline{\mathbb D}=\{z\in\mathbb C\colon |z|\leqslant1\}$.
We next establish several general properties of KS-algebras concerning their reducing projections and invariant projection lattices.
Assertion~(4) was proved by An, Qin, Qian, and Su \cite[Theorem~2.2]{AQQS-26}.
We give an alternative proof avoiding the type decomposition of von Neumann algebras.

\begin{proposition}\label{prop reducing}
Let $\mathcal A\subseteq\mathcal B(\mathcal H)$ be a KS-algebra.
The following statements hold.
\begin{enumerate}
\item[$(1)$] If $\mathcal A$ is a strong KS-algebra, then $\mathcal A$ is irreducible.
\item[$(2)$] $W^*(\mathcal A)'\cap\Delta(\mathcal A)=\mathbb CI$.
\item[$(3)$] $W^*(\mathcal A)'$ is a finite von Neumann algebra.
\item[$(4)$] $\mathcal A$ is self-adjoint if and only if $\mathcal A=\mathcal B(\mathcal H)$.
\item[$(5)$] If $\mathcal A$ is reducible, then $\operatorname{Lat}\mathcal A$ contains a homeomorphic copy of $\overline{\mathbb D}$ in the operator norm topology.
\end{enumerate}
\end{proposition}

\begin{proof}
(1) This follows immediately from \cref{lem extension}.

(2) Suppose to the contrary that $E\in W^*(\mathcal A)'\cap\Delta(\mathcal A)$ is a nontrivial projection.
By \cref{lem extension}, $\mathcal B=\mathcal A+E\mathcal B(\mathcal H)(I-E)$ is a reflexive algebra with $\mathcal B\supsetneq\mathcal A$ and $\Delta(\mathcal B)=\Delta(\mathcal A)$.
This contradicts the KS maximality of $\mathcal A$.
Since $W^*(\mathcal A)'\cap\Delta(\mathcal A)$ is a von Neumann algebra, the conclusion follows.

(3) Let $\mathcal M=W^*(\mathcal A)'$.
Suppose to the contrary that $\mathcal M$ is infinite.
Then there exists an isometry $V\in\mathcal M$ such that $VV^*\ne I$.
Let
\begin{equation*}
	P_1=I-VV^*,
	\qquad
	P_2=VP_1V^*,
	\qquad
	P_3=VP_2V^*,
	\qquad
	T=V^2P_1.
\end{equation*}
Clearly, $P_1,P_2,P_3$ are mutually orthogonal nonzero projections in $\mathcal M$.
Let
\begin{equation*}
	\mathcal L=\{Q\in\operatorname{Lat}\mathcal A\colon
	Q\leqslant I-P_1~\text{or}~P_3\leqslant Q\}.
\end{equation*}
Since $T=P_3TP_1$, we have $T\in\operatorname{Alg}\mathcal L$.
On the other hand, since $P_1\in\mathcal A'$ and $TP_1=T\ne0=P_1T$, we have $T\notin\mathcal A$.
Consequently, $\mathcal A\subsetneq\operatorname{Alg}\mathcal L$.

Since every projection in $\mathcal M$ belongs to $\operatorname{Lat}\mathcal A$, it follows from the definition of $\mathcal L$ that every projection in $(I-P_1)\mathcal M(I-P_1)$ and the complement of every projection in $(I-P_3)\mathcal M(I-P_3)$ belong to $\mathcal L$.
Consequently, we have
\begin{equation*}
	(I-P_1)\mathcal M(I-P_1)\subseteq\mathcal L'',
	\qquad
	(I-P_3)\mathcal M(I-P_3)\subseteq\mathcal L''.
\end{equation*}
Since $V(I-P_1)\in(I-P_1)\mathcal M(I-P_1)$ and $VP_1=P_2VP_1\in(I-P_3)\mathcal M(I-P_3)$, we obtain
\begin{equation*}
	V=V(I-P_1)+VP_1\in\mathcal L''.
\end{equation*}
Let $Q\in\operatorname{Lat}\mathcal A$.
Since $V\in\mathcal A'$ is an isometry, we have
\begin{equation*}
	VQV^*\in\operatorname{Lat}\mathcal A,
	\qquad
	VQV^*\leqslant VV^*=I-P_1.
\end{equation*}
Thus, $VQV^*\in\mathcal L$, and hence $Q=V^*(VQV^*)V\in\mathcal L''$.
Therefore, $\mathcal L\subseteq\operatorname{Lat}\mathcal A \subseteq\mathcal L''$ and
\begin{equation*}
	\Delta(\operatorname{Alg}\mathcal L)
	=\mathcal L'
	=(\operatorname{Lat}\mathcal A)'
	=\Delta(\mathcal A).
\end{equation*}
This contradicts the KS maximality of $\mathcal A$.

(4) It suffices to prove the necessity.
Suppose that $\mathcal A$ is self-adjoint.
Then $\mathcal A$ is a von Neumann algebra and $\operatorname{Lat}\mathcal A=\mathcal P(\mathcal A')$, where $\mathcal P(\mathcal A')$ denotes the set of projections in $\mathcal A'$.
It follows from (2) that $\mathcal A'\cap\mathcal A=\mathbb CI$.
Thus, both $\mathcal A$ and $\mathcal A'$ are factors.
Suppose to the contrary that $\mathcal A'\ne\mathbb CI$.
Then there exists a system of matrix units $\{E_{ij}\}_{1\leqslant i,j\leqslant 2}$ in $\mathcal A'$ with $E_{11}+E_{22}\leqslant I$.
Let $P=\frac12(E_{11}+E_{12}+E_{21}+E_{22})\in\mathcal P(\mathcal A')$ and let
\begin{equation*}
	\mathcal L=\{Q\in\mathcal P(\mathcal A')\colon
	Q\leqslant I-E_{22}\}\cup\{P\}.
\end{equation*}
Since every projection in $(I-E_{22})\mathcal A'(I-E_{22})$ belongs to $\mathcal L$, we have
\begin{equation*}
	(I-E_{22})\mathcal A'(I-E_{22})\subseteq\mathcal L''.
\end{equation*}
Moreover, since $E_{11},I-E_{22}\in\mathcal L$, we obtain $E_{21}=2E_{22}PE_{11}\in\mathcal L''$.
It follows that
\begin{align*}
	E_{22}\mathcal A'(I-E_{22})
	&=E_{21}E_{11}\mathcal A'(I-E_{22})\subseteq\mathcal L'',\\
	E_{22}\mathcal A'E_{22}
	&=E_{21}E_{11}\mathcal A'E_{11}E_{12}\subseteq\mathcal L''.
\end{align*}
Consequently, $\mathcal A'=\mathcal L''$, and hence $\Delta(\operatorname{Alg}\mathcal L)=\mathcal L'=\mathcal A=\Delta(\mathcal A)$.
Since $\mathcal L\subseteq\operatorname{Lat}\mathcal A$, the KS maximality of $\mathcal A$ implies that $\operatorname{Alg}\mathcal L=\mathcal A$.
Let $X=I-E_{22}-E_{12}$.
Since
\begin{equation*}
	X(I-E_{22})=I-E_{22},
	\qquad
	XP=0,
\end{equation*}
we have $X\in\operatorname{Alg}\mathcal L=\mathcal A$.
However, $XE_{22}=-E_{12}\ne0=E_{22}X$, a contradiction.
Therefore, $\mathcal A'=\mathbb CI$, and hence $\mathcal A=\mathcal B(\mathcal H)$.

(5) Let $E\in W^*(\mathcal A)'$ be a nontrivial projection.
Since $E\notin\Delta(\mathcal A)$ by (2), there exists $P\in\operatorname{Lat}\mathcal A$ such that $EP\ne PE$.
Let
\begin{equation*}
	S_z=I+\frac{z}{2}E\in\mathcal A'\qquad (z\in\overline{\mathbb D}).
\end{equation*}
Since $S_z$ is invertible, the projection $P_z$ onto $S_zP\mathcal H$ lies in $\operatorname{Lat}\mathcal A$.
Moreover, since $S_zPS_z^{-1}P_z=P_z$, $(I-P_w)S_wP=0$, and $\|S_z^{-1}\|\leqslant2$, we have
\begin{align*}
	\|(I-P_w)P_z\|
	&=\|(I-P_w)S_zPS_z^{-1}P_z\|\\
	&=\|(I-P_w)(S_z-S_w)PS_z^{-1}P_z\|\\
	&\leqslant2\|S_z-S_w\|=|z-w|
\end{align*}
for every $z,w\in\overline{\mathbb D}$.
Interchanging $z$ and $w$, we obtain
\begin{equation*}
	\|P_z-P_w\|
	=\max\{\|(I-P_w)P_z\|,\|(I-P_z)P_w\|\}
	\leqslant|z-w|.
\end{equation*}
Thus, the map $z\mapsto P_z$ is norm continuous.
Suppose that $P_z=P_w$ for some distinct $z,w\in\overline{\mathbb D}$.
Then $S_w^{-1}S_zP\mathcal H=P\mathcal H$.
Since
\begin{equation*}
	S_w^{-1}S_z=I+\frac{z-w}{2+w}E,
\end{equation*}
we obtain $EP\mathcal H\subseteq P\mathcal H$.
Since $E$ is self-adjoint, we have $EP=PE$, a contradiction.
Thus, the map $z\mapsto P_z$ is a continuous injection from the compact space $\overline{\mathbb D}$ into $\operatorname{Lat}\mathcal A$, and hence is a homeomorphism onto its image.
\end{proof}

An immediate consequence of \cref{prop reducing}~(5) is the following.

\begin{corollary}\label{cor countable}
Every KS-algebra with a countable KS-lattice is irreducible.
\end{corollary}

\begin{remark}\label{rem counter}
By \cref{prop reducing}~(1), the augmented triangular algebra is not a strong KS-algebra.
Moreover, it follows from \cref{rem AT-lattice,prop AT-reducible} that the countability assumption in \cref{cor countable} cannot be replaced by separability in the operator norm topology.
\end{remark}

\subsection{Amplifications and similarity of KS-algebras}
\label{subsec amplification}

In this subsection, we show that every reflexive algebra admits an amplification similar to a strong KS-algebra.
For a nonzero Hilbert space $\mathcal G$, we denote by $\mathcal A\,\overline{\otimes}\,\mathcal B(\mathcal G)$ the weak operator closure of the algebraic tensor product $\mathcal A\odot\mathcal B(\mathcal G)$.
We first recall the following facts about amplification (see also \cite[Remark~5.0.3]{Ravichandran-09}).

\begin{lemma}\label{lem amplification}
Let $\mathcal A\subseteq\mathcal B(\mathcal H)$ be a reflexive algebra and let $\mathcal G$ be a nonzero Hilbert space.
Then $\mathcal A_0=\mathcal A\,\overline{\otimes}\,\mathcal B(\mathcal G)$ is reflexive and
\begin{equation*}
	\operatorname{Lat}\mathcal A_0
	=\{P\otimes I_{\mathcal G}\colon P\in\operatorname{Lat}\mathcal A\},
	\qquad
	\Delta(\mathcal A_0)
	=\Delta(\mathcal A)\,\overline{\otimes}\,\mathcal B(\mathcal G).
\end{equation*}
Moreover, $\mathcal A_0$ is a KS-algebra if and only if $\mathcal A$ is a KS-algebra.
\end{lemma}

\begin{proof}
Fix an orthonormal basis of $\mathcal G$.
Then an operator in $\mathcal B(\mathcal H\otimes\mathcal G)$ belongs to $\mathcal A_0$ if and only if all its matrix entries relative to this basis belong to $\mathcal A$.
Indeed, the necessity follows from the weak-operator closedness of $\mathcal A$, while the sufficiency follows by taking finite matrix compressions and passing to the strong-operator limit.
Applying this observation to an operator and its adjoint, we obtain
\begin{equation*}
	\Delta(\mathcal A_0)
	=\Delta(\mathcal A)\,\overline{\otimes}\,\mathcal B(\mathcal G).
\end{equation*}
Since $I_{\mathcal H}\otimes\mathcal B(\mathcal G)\subseteq\mathcal A_0$, every projection in $\operatorname{Lat}\mathcal A_0$ commutes with $I_{\mathcal H}\otimes\mathcal B(\mathcal G)$ and hence has the form $P\otimes I_{\mathcal G}$ for some projection $P\in\mathcal B(\mathcal H)$.
Clearly, $P\otimes I_{\mathcal G}\in\operatorname{Lat}\mathcal A_0$ if and only if $P\in\operatorname{Lat}\mathcal A$.
It follows that
\begin{equation*}
	\operatorname{Lat}\mathcal A_0
	=\{P\otimes I_{\mathcal G}\colon P\in\operatorname{Lat}\mathcal A\}.
\end{equation*}
By the matrix entry characterization and the reflexivity of $\mathcal A$, we have
\begin{equation*}
	\operatorname{Alg}\operatorname{Lat}\mathcal A_0
	=(\operatorname{Alg}\operatorname{Lat}\mathcal A)
	\,\overline{\otimes}\,\mathcal B(\mathcal G)
	=\mathcal A_0.
\end{equation*}
Hence $\mathcal A_0$ is reflexive.

Suppose that $\mathcal A$ is a KS-algebra.
Let $\mathcal C_0$ be a reflexive algebra containing $\mathcal A_0$ with $\Delta(\mathcal C_0)=\Delta(\mathcal A_0)$.
Since $\operatorname{Lat}\mathcal C_0\subseteq\operatorname{Lat}\mathcal A_0$, there exists a family $\mathcal L\subseteq\operatorname{Lat}\mathcal A$ such that
\begin{equation*}
	\operatorname{Lat}\mathcal C_0
	=\{P\otimes I_{\mathcal G}\colon P\in\mathcal L\}.
\end{equation*}
Thus, $\mathcal C_0=(\operatorname{Alg}\mathcal L)\,\overline{\otimes}\,\mathcal B(\mathcal G)$ by the reflexivity of $\mathcal C_0$ and the same matrix entry argument.
Consequently, we have
\begin{equation*}
	\Delta(\operatorname{Alg}\mathcal L)\,\overline{\otimes}\,\mathcal B(\mathcal G)
	=\Delta(\mathcal C_0)
	=\Delta(\mathcal A)\,\overline{\otimes}\,\mathcal B(\mathcal G).
\end{equation*}
Hence $\Delta(\operatorname{Alg}\mathcal L)=\Delta(\mathcal A)$.
Since $\mathcal A\subseteq\operatorname{Alg}\mathcal L$, the KS maximality of $\mathcal A$ implies that $\operatorname{Alg}\mathcal L=\mathcal A$.
Thus, $\mathcal C_0=\mathcal A_0$, proving that $\mathcal A_0$ is a KS-algebra.

Conversely, suppose that $\mathcal A_0$ is a KS-algebra.
Let $\mathcal C$ be a reflexive algebra containing $\mathcal A$ with $\Delta(\mathcal C)=\Delta(\mathcal A)$.
Then $\mathcal C\,\overline{\otimes}\,\mathcal B(\mathcal G)$ is a reflexive algebra containing $\mathcal A_0$ with the same diagonal.
By the KS maximality of $\mathcal A_0$, we have
\begin{equation*}
	\mathcal C\,\overline{\otimes}\,\mathcal B(\mathcal G)
	=\mathcal A\,\overline{\otimes}\,\mathcal B(\mathcal G).
\end{equation*}
Thus, $\mathcal C=\mathcal A$.
Therefore, $\mathcal A$ is a KS-algebra.
\end{proof}

\begin{remark}\label{rem finite-reducing}
For every integer $n\geqslant 1$, there exists a KS-algebra having a unique nonzero finite-dimensional reducing subspace of dimension $n$.
Indeed, the tensor product $\mathcal A_{\mathcal T}\otimes M_n(\mathbb C)$ is a KS-algebra by \cref{prop AT-reducible,lem amplification}.
Moreover, $\mathcal H_1\otimes\mathbb C^n$ is its unique nonzero finite-dimensional reducing subspace by \cref{cor finite-reducing}.
\end{remark}

Now we prove our second theorem.

\begin{proof}[Proof of \Cref{thm amplification}]
Let $\Lambda$ be the closed unit ball of $\mathcal B(\mathcal H)$ and let $\mathcal G=\ell^2(\Lambda)\otimes\mathbb C^2$.
Since $\Lambda$ is uncountable, $\mathcal G$ is nonseparable.
Let
\begin{equation*}
	\mathcal H\otimes\mathcal G=\bigoplus_{T\in\Lambda}(\mathcal H\oplus\mathcal H),
	\qquad
	\mathcal A_0=\mathcal A\,\overline{\otimes}\,\mathcal B(\mathcal G),
	\qquad
	S=\bigoplus_{T\in\Lambda}\begin{pmatrix}I&T\\0&I\end{pmatrix}.
\end{equation*}
Then $S$ is invertible and $\|S\|,\|S^{-1}\|\leqslant2$.
By \cref{lem amplification}, $\mathcal A_0$ is reflexive, and hence so is $\mathcal B=S\mathcal A_0S^{-1}$.
Let $\mathcal C$ be an algebra properly containing $\mathcal B$.
Then there exists $X\in S^{-1}\mathcal CS\setminus\mathcal A_0$ with $\|X\|\leqslant 1$.
Since an operator belongs to $\mathcal A_0$ if and only if all its matrix entries relative to the canonical orthonormal basis of $\mathcal G$ belong to $\mathcal A$, there exists a matrix entry $T_0$ of $X$ such that $T_0\in\Lambda\setminus\mathcal A$.
For every $T\in\Lambda$, let $P_T$ be the projection onto the first copy of $\mathcal H$ in the summand indexed by $T$.
Since $I_{\mathcal H}\otimes\mathcal B(\mathcal G)\subseteq\mathcal A_0\subseteq S^{-1}\mathcal CS$, multiplying $X$ on both sides by suitable matrix units, we obtain
\begin{equation*}
	\begin{pmatrix}0&T_0\\0&0\end{pmatrix}
	\oplus
	\bigoplus_{T\in\Lambda\setminus\{T_0\}}
	\begin{pmatrix}0&0\\0&0\end{pmatrix}
	\in S^{-1}\mathcal CS.
\end{equation*}
It follows that
\begin{equation*}
	S^{-1}P_{T_0}S
	=\begin{pmatrix}I&T_0\\0&0\end{pmatrix}
	\oplus
	\bigoplus_{T\in\Lambda\setminus\{T_0\}}
	\begin{pmatrix}0&0\\0&0\end{pmatrix}
	\in S^{-1}\mathcal CS\setminus\mathcal A_0.
\end{equation*}
Thus, $P_{T_0}\in\mathcal C\setminus\mathcal B$, and hence $\Delta(\mathcal B)\subsetneq\Delta(\mathcal C)$.
Therefore, $\mathcal B$ is a strong KS-algebra.
\end{proof}

\begin{remark}\label{rem similarity}
The similarity in \cref{thm amplification} can be chosen arbitrarily close to the identity.
Indeed, given $\varepsilon>0$, we may replace $T$ by $\varepsilon T$ in the definition of $S$.
The same argument applies, and we have $\|S-I\|\leqslant\varepsilon$ and $\|S^{-1}-I\|\leqslant\varepsilon$.
\end{remark}

We conclude this section with several applications of \cref{thm amplification}.

\begin{corollary}\label{cor applications}
The following statements hold.
\begin{enumerate}
\item[$(1)$] Every abelian von Neumann algebra is isomorphic, as a Banach algebra, to the center of a strong KS-algebra.
\item[$(2)$] Every reflexive lattice of projections is order isomorphic to the invariant projection lattice of a strong KS-algebra.
\item[$(3)$] There exists a reducible KS-algebra which is similar to an irreducible strong KS-algebra.
\item[$(4)$] There exists an infinite-dimensional semisimple strong KS-algebra acting on a nonseparable Hilbert space and containing no nonzero compact operators.
\end{enumerate}
\end{corollary}

\begin{proof}
(1) Let $\mathcal A\subseteq\mathcal B(\mathcal H)$ be an abelian von Neumann algebra.
By \cref{thm amplification}, there exist a Hilbert space $\mathcal G$ and an invertible operator $S\in\mathcal B(\mathcal H\otimes\mathcal G)$ such that
\begin{equation*}
	\mathcal B=S(\mathcal A\,\overline{\otimes}\,\mathcal B(\mathcal G))S^{-1}
\end{equation*}
is a strong KS-algebra.
Since the center of $\mathcal A\,\overline{\otimes}\,\mathcal B(\mathcal G)$ is $\mathcal A\otimes I_{\mathcal G}$, the map
\begin{equation*}
	A\mapsto S(A\otimes I_{\mathcal G})S^{-1}
\end{equation*}
is a Banach algebra isomorphism from $\mathcal A$ onto the center of $\mathcal B$.

(2) Let $\mathcal L$ be a reflexive lattice of projections on a Hilbert space $\mathcal H$ and let $\mathcal A=\operatorname{Alg}\mathcal L$.
By \cref{thm amplification}, there exist a Hilbert space $\mathcal G$ and an invertible operator $S\in\mathcal B(\mathcal H\otimes\mathcal G)$ such that
\begin{equation*}
	\mathcal B=S(\mathcal A\,\overline{\otimes}\,\mathcal B(\mathcal G))S^{-1}
\end{equation*}
is a strong KS-algebra.
Since $\operatorname{Lat}\mathcal A=\mathcal L$, it follows from \cref{lem amplification} that
\begin{equation*}
	\operatorname{Lat}(\mathcal A\,\overline{\otimes}\,\mathcal B(\mathcal G))
	=\{P\otimes I_{\mathcal G}\colon P\in\mathcal L\}.
\end{equation*}
For every $P\in\mathcal L$, let $\Phi(P)$ be the projection onto $S(P\mathcal H\otimes\mathcal G)$.
Clearly, $\Phi$ is an order isomorphism from $\mathcal L$ onto $\operatorname{Lat}\mathcal B$.

(3) By \cref{thm amplification}, there exists a Hilbert space $\mathcal G$ such that $\mathcal A_{\mathcal T}\,\overline{\otimes}\,\mathcal B(\mathcal G)$ is similar to a strong KS-algebra $\mathcal B$.
By \cref{prop AT-reducible,lem amplification}, $\mathcal A_{\mathcal T}\,\overline{\otimes}\,\mathcal B(\mathcal G)$ is a KS-algebra.
Clearly, it is reduced by $\mathcal H_1\otimes\mathcal G$.
Moreover, $\mathcal B$ is irreducible by \cref{prop reducing}~(1).

(4) Let $\mathcal H$ be an infinite-dimensional Hilbert space.
Applying \cref{thm amplification} to $\mathbb CI_{\mathcal H}$, we obtain a nonseparable Hilbert space $\mathcal G$ such that $I_{\mathcal H}\otimes\mathcal B(\mathcal G)$ is similar to a strong KS-algebra.
Since $I_{\mathcal H}\otimes\mathcal B(\mathcal G)$ is isomorphic to $\mathcal B(\mathcal G)$ as a Banach algebra, it is infinite dimensional and semisimple.
Moreover, since $\mathcal H$ is infinite dimensional, we have
\begin{equation*}
	(I_{\mathcal H}\otimes\mathcal B(\mathcal G))
	\cap\mathcal K(\mathcal H\otimes\mathcal G)=\{0\}.
\end{equation*}
The conclusion follows since similarity preserves both semisimplicity and compactness.
\end{proof}

\section{Cohomology of the augmented triangular algebra}
\label{sec cohomology}

For certain classes of KS-algebras $\mathcal A\subseteq\mathcal B(\mathcal H)$, it has been shown that every bounded derivation from $\mathcal A$ into $\mathcal B(\mathcal H)$ is inner (see \cite[Theorem~3.1]{ACS-24} and \cite[Theorem~3.1]{AFZ-25}).
In contrast, the augmented triangular algebra $\mathcal A_{\mathcal T}$ admits bounded derivations into $\mathcal B(\mathcal H)$ which are not inner.
In this section, we prove \cref{thm cohomology}.

Let $\mathcal A$ be a Banach algebra and $\mathcal X$ a Banach $\mathcal A$-bimodule.
A bounded linear map $\delta\colon\mathcal A\to\mathcal X$
is called a \emph{derivation} if
\begin{equation*}
	\delta(AB)=\delta(A)B+A\delta(B)
	\qquad(A,B\in\mathcal A).
\end{equation*}
A derivation $\delta$ is said to be \emph{inner} if there exists $X\in\mathcal X$ such that $\delta(A)=XA-AX$ for every $A\in\mathcal A$.
For an operator algebra $\mathcal A\subseteq\mathcal B(\mathcal H)$, a derivation $\delta\colon\mathcal A\to\mathcal B(\mathcal H)$ is said to be \emph{spatial} if there exists $X\in\mathcal B(\mathcal H)$ such that $\delta(A)=XA-AX$ for every $A\in\mathcal A$.
The \emph{first continuous Hochschild cohomology group} $H^1(\mathcal A,\mathcal X)$ is the quotient of the space of bounded derivations from $\mathcal A$ into $\mathcal X$ by the subspace of inner derivations.

Recall that $\mathcal T$ is the strictly upper triangular operator algebra on $\ell^2(\mathbb Z)$.
Let $U\in\mathcal T$ be the backward bilateral shift operator defined by $Ue_n=e_{n-1}$ for every $n\in\mathbb Z$.
Define a bounded linear map
\begin{equation*}
	\pi\colon\mathcal T\to\ell^\infty(\mathbb Z),
	\qquad
	\pi(T)=(\langle Te_{n+1},e_n\rangle)_{n\in\mathbb Z}.
\end{equation*}
Write $\mathcal T^2=\operatorname{span}\{ST\colon S,T\in\mathcal T\}$.
The following lemma identifies the quotient $\mathcal T/\mathcal T^2$ with $\ell^\infty(\mathbb Z)$ via the first superdiagonal map.

\begin{lemma}\label{lem superdiagonal}
The map $\pi$ is surjective and $\ker\pi=\mathcal T^2$.
\end{lemma}

\begin{proof}
For a sequence $(d_n)_{n\in\mathbb Z}\in\ell^\infty(\mathbb Z)$, let $D$ be the diagonal operator defined by $De_n=d_ne_n$.
Then $DU\in\mathcal T$ and $\pi(DU)=(d_n)_{n\in\mathbb Z}$.
Thus, $\pi$ is surjective.
Clearly, $\mathcal T^2\subseteq\ker\pi$.
Conversely, if $T\in\ker\pi$, then $U^*T\in\mathcal T$.
Hence $T=U(U^*T)\in\mathcal T^2$.
\end{proof}

Let $\mathcal D$ be the diagonal algebra on $\mathcal H_2=\ell^2(\mathbb Z)$ with respect to the canonical orthonormal basis $\{e_n\}_{n\in\mathbb Z}$.
The following lemma shows that every bounded derivation from $\mathcal T$ into $\mathcal B(\mathcal H_2)$ is spatial.

\begin{lemma}\label{lem spatial}
For every bounded derivation $\delta\colon\mathcal T\to\mathcal B(\mathcal H_2)$, there exists $X\in\mathcal B(\mathcal H_2)$ with $\|X\|\leqslant\|\delta\|$ such that
\begin{equation*}
	\delta(T)=XT-TX\qquad(T\in\mathcal T).
\end{equation*}
Moreover, if $\delta(\mathcal T)\subseteq \mathbb CI_{\mathcal H_2}+\mathcal T$, then $X\in\mathcal D+\mathcal T$ and $\delta(\mathcal T)\subseteq\mathcal T$.
\end{lemma}

\begin{proof}
For every $n\in\mathbb Z$, define $X_n\in\mathcal B(\mathcal H_2)$ by
\begin{equation*}
	X_n\xi=\delta\bigl((E_{n-1}\xi)\,\hat\otimes\,e_n\bigr)e_n
	\qquad(\xi\in\mathcal H_2).
\end{equation*}
Clearly, $\|X_n\|\leqslant\|\delta\|$.
Let $X$ be a weak-operator cluster point of $\{X_n\}_{n\in\mathbb Z}$ as $n\to\infty$.
Then $\|X\|\leqslant\|\delta\|$.
Let $T\in\mathcal T$ and $\xi\in E_{n-1}\mathcal H_2$.
Since $T\xi\in E_{n-1}\mathcal H_2$, we have
\begin{equation*}
	X_nT\xi
	=\delta\bigl((T\xi)\,\hat\otimes\,e_n\bigr)e_n
	=\delta\bigl(T(\xi\,\hat\otimes\,e_n)\bigr)e_n
	=\delta(T)\xi+TX_n\xi.
\end{equation*}
Since $\bigcup_{n\in\mathbb Z}E_n\mathcal H_2$ is dense in $\mathcal H_2$, passing to the limit in the weak-operator topology gives $\delta(T)=XT-TX$.
Suppose now that $\delta(\mathcal T)\subseteq
\mathbb CI_{\mathcal H_2}+\mathcal T$.
Write $E_{mn}=e_m\,\hat\otimes\,e_n$ for $m,n\in\mathbb Z$.
For every $m<n$, since $\delta(E_{mn})=XE_{mn}-E_{mn}X$ has finite rank and constant diagonal, we have $\delta(E_{mn})\in\mathcal T$.
Consequently,
\begin{equation*}
	Xe_m=\delta(E_{m,m+1})e_{m+1}+E_{m,m+1}Xe_{m+1}\in E_m\mathcal H_2
	\qquad(m\in\mathbb Z).
\end{equation*}
Thus, $X\in\mathcal D+\mathcal T$.
It follows that $\delta(\mathcal T)\subseteq\mathcal T$.
\end{proof}

We are now ready to prove \cref{thm cohomology}.

\begin{proof}[Proof of \Cref{thm cohomology}]
(1) Let $\delta\colon\mathcal A_{\mathcal T}\to\mathcal A_{\mathcal T}$ be a bounded derivation.
For every $T\in\mathcal T$, write
\begin{equation*}
	\delta\begin{pmatrix}0&0\\0&T\end{pmatrix}
	=\begin{pmatrix}
		\varphi(T)&0\\
		0&\delta_0(T)
	\end{pmatrix},
\end{equation*}
where $\varphi(T)\in\mathbb C$ and $\delta_0(T)-\varphi(T)I\in\mathcal T$.
Clearly, $\delta_0\colon\mathcal T\to\mathcal B(\mathcal H_2)$ is a bounded derivation with $\delta_0(\mathcal T)\subseteq\mathbb CI_{\mathcal H_2}+\mathcal T$.
By \cref{lem spatial}, we have $\delta_0(\mathcal T)\subseteq\mathcal T$ and there exists $X\in\mathcal D+\mathcal T$ such that
\begin{equation*}
	\delta_0(T)=XT-TX\qquad(T\in\mathcal T).
\end{equation*}
In particular, $\varphi=0$.
Write $X=D+S$ with $D\in\mathcal D$ and $S\in\mathcal T$.
Let
\begin{equation*}
	\delta_D(A)=(0\oplus D)A-A(0\oplus D)
	\qquad(A\in\mathcal A_{\mathcal T}).
\end{equation*}
Clearly, $\delta_D$ is a bounded derivation on $\mathcal A_{\mathcal T}$.
Since $\delta(I)=0$, we have
\begin{equation*}
	\delta(A)-\delta_D(A)=(0\oplus S)A-A(0\oplus S)
	\qquad(A\in\mathcal A_{\mathcal T}).
\end{equation*}
Thus, $\delta-\delta_D$ is inner.
Consequently, the linear map
\begin{equation*}
	\mathcal D\to
	H^1(\mathcal A_{\mathcal T},\mathcal A_{\mathcal T}),
	\qquad D\mapsto[\delta_D]
\end{equation*}
is surjective.
Moreover, $\delta_D$ is inner if and only if there exists
$T\in\mathcal T$ such that
\begin{equation*}
	0\oplus(D-T)\in\mathcal A_{\mathcal T}'.
\end{equation*}
By \cref{lem AT-commutant} and $\mathcal D\cap\mathcal T=\{0\}$, this is equivalent to $D\in\mathbb CI_{\mathcal H_2}$.
Hence
\begin{equation*}
	H^1(\mathcal A_{\mathcal T},\mathcal A_{\mathcal T})
	\cong\mathcal D/\mathbb CI_{\mathcal H_2}
	\cong\ell^\infty(\mathbb Z)/\mathbb C\mathbf 1.
\end{equation*}
This gives (1).

(2) Let $\delta\colon\mathcal A_{\mathcal T}\to\mathcal B(\mathcal H)$ be a bounded derivation.
For every $T\in\mathcal T$, write
\begin{equation*}
	\delta\begin{pmatrix}0&0\\0&T\end{pmatrix}
	=\begin{pmatrix}
		\varphi(T)&f(T)\\
		g(T)&\delta_0(T)
	\end{pmatrix}.
\end{equation*}
Since $\delta$ is a derivation, we have
\begin{equation*}
	\varphi(ST)=0,
	\quad
	f(ST)=f(S)T,
	\quad
	g(ST)=Sg(T),
\end{equation*}
and $\delta_0(ST)=\delta_0(S)T+S\delta_0(T)$ for every $S,T\in\mathcal T$.
By \cref{lem superdiagonal}, there exists a unique $\psi\in\ell^\infty(\mathbb Z)^*$ such that $\varphi=\psi\circ\pi$.
By \cref{lem spatial}, there exists $X\in\mathcal B(\mathcal H_2)$ such that
\begin{equation*}
	\delta_0(T)=XT-TX\qquad(T\in\mathcal T).
\end{equation*}
Recall that $U\in\mathcal T$ is the backward bilateral shift operator.
Since $U^*TU,UTU^*\in\mathcal T$ for every $T\in\mathcal T$, we have
\begin{align*}
	f(T)U&=f(TU)=f\bigl(U(U^*TU)\bigr)=f(U)U^*TU,\\
	Ug(T)&=g(UT)=g\bigl((UTU^*)U\bigr)=UTU^*g(U).
\end{align*}
It follows that $f(T)=f(U)U^*T$ and $g(T)=TU^*g(U)$ for every $T\in\mathcal T$.
Let
\begin{equation*}
	Y=\begin{pmatrix}
		0&f(U)U^*\\
		-U^*g(U)&X
	\end{pmatrix}\in\mathcal B(\mathcal H).
\end{equation*}
Since $\delta(I)=0$, we have
\begin{equation*}
	\delta(A)=YA-AY+\psi(\pi(T))E,
	\qquad
	A=\begin{pmatrix}\lambda&0\\0&\lambda I+T\end{pmatrix}\in\mathcal A_{\mathcal T}.
\end{equation*}
For every $\psi\in\ell^\infty(\mathbb Z)^*$, define
\begin{equation*}
	\delta_\psi(A)=\psi(\pi(T))E,
	\qquad
	A=\begin{pmatrix}\lambda&0\\0&\lambda I+T\end{pmatrix}\in\mathcal A_{\mathcal T}.
\end{equation*}
Since $\pi(ST)=0$ for every $S,T\in\mathcal T$, it is easy to verify that $\delta_\psi$ is a bounded derivation from $\mathcal A_{\mathcal T}$ into $\mathcal B(\mathcal H)$.
By the preceding argument, the linear map
\begin{equation*}
	\ell^\infty(\mathbb Z)^*\to
	H^1(\mathcal A_{\mathcal T},\mathcal B(\mathcal H)),
	\qquad\psi\mapsto[\delta_\psi]
\end{equation*}
is surjective.
Note that $E(YA-AY)E=0$ for every $Y\in\mathcal B(\mathcal H)$ and $A\in\mathcal A_{\mathcal T}$.
If $\delta_\psi$ is inner, then
$\psi(\pi(T))=0$ for every $T\in\mathcal T$.
By the surjectivity of $\pi$, we obtain $\psi=0$.
Thus, the above map is injective.
Hence
\begin{equation*}
	H^1(\mathcal A_{\mathcal T},\mathcal B(\mathcal H))
	\cong\ell^\infty(\mathbb Z)^*.
\end{equation*}
This completes the proof.
\end{proof}

\begin{remark}\label{rem cohomology}
By \cref{thm cohomology}, both $H^1(\mathcal A_{\mathcal T},\mathcal A_{\mathcal T})$ and $H^1(\mathcal A_{\mathcal T},\mathcal B(\mathcal H))$ are infinite dimensional.
Moreover, every bounded derivation on $\mathcal A_{\mathcal T}$ is spatial, whereas there exist bounded derivations from $\mathcal A_{\mathcal T}$ into $\mathcal B(\mathcal H)$ which are not spatial.
\end{remark}

\section*{Acknowledgments}

The author would like to thank Professor Wei Yuan for his valuable comments and suggestions, and for his kind encouragement.

\renewcommand{\baselinestretch}{1.0}\selectfont

\end{document}